\documentclass[11pt,a4paper]{article}
\usepackage[T1]{fontenc}
\usepackage{lmodern,microtype,needspace}
\usepackage[a4paper,hmargin=30mm,top=25mm,bottom=26mm]{geometry}
\usepackage{amsmath,amssymb,amsthm}
\usepackage[hidelinks,bookmarksnumbered]{hyperref}
\hypersetup{pdftitle={A square-root bound on the minimum out-degree deficit in prescribed-order subdigraphs},
  pdfauthor={Yiming Hao, Jianing Liu, Zhijun Xu},
  pdfsubject={Minimum out-degree in induced subdigraphs},
  pdfkeywords={prescribed order, minimum out-degree, discrepancy}}
\newtheorem{theorem}{Theorem}[section]
\newtheorem{lemma}[theorem]{Lemma}
\newtheorem{corollary}[theorem]{Corollary}
\theoremstyle{remark}
\newtheorem*{remark}{Remark}
\numberwithin{equation}{section}
\newcommand{\E}{\mathbb E}
\newcommand{\Prob}{\mathbb P}
\newcommand{\F}{\mathcal F}

\newcommand{\mathschool}{School of Mathematical Sciences and LPMC, Nankai
  University, Tianjin 300071, China.}
\newcommand{\authormail}[1]{\mbox{\href{mailto:#1}{\nolinkurl{#1}}}}
\newcommand{\frontlabel}[1]{\par\addvspace{.6\baselineskip}\small\noindent
  \hspace*{1.35em}\textbf{#1.}\enspace\ignorespaces}
\renewenvironment{abstract}{\frontlabel{Abstract}}{\par}
\newenvironment{keywords}{\frontlabel{Key words}}{\par}
\makeatletter
\renewcommand{\@maketitle}{\begin{center}
  {\large\bfseries\@title\par}
  \ifx\@author\@empty\else\vspace{.7\baselineskip}
    {\normalsize\scshape\@author\par}\fi
  \end{center}\vspace{.4\baselineskip}}
\makeatother
\title{A square-root bound on the minimum out-degree deficit\\
  in prescribed-order subdigraphs}
\author{Yiming Hao\thanks{\mathschool\ Email: \authormail{1120230031@mail.nankai.edu.cn}.},
  Jianing Liu\thanks{\mathschool\ Email: \authormail{liujianing@mail.nankai.edu.cn}.},
  and Zhijun Xu\thanks{\mathschool\ Email: \authormail{zhj_xu@mail.nankai.edu.cn}.}}
\date{}
\begin{document}
\setlength{\abovedisplayskip}{8pt plus 3pt minus 3pt}
\setlength{\belowdisplayskip}{8pt plus 3pt minus 3pt}
\maketitle

\begin{abstract}
Motivated by a question of Nash-Williams, Alon asked how large a minimum
out-degree one can guarantee in a subdigraph on half the vertices.
We prove that, for integers \(N,s\ge1\) and \(0\le m\le N\), one can
choose \(m\) vertices in any \(N\)-vertex digraph of minimum out-degree
at least \(s\) so that every vertex has at least \(ms/N-C\sqrt{s}\)
out-neighbors among the chosen vertices, with \(C=2^{15}\).
Together with the tournament construction of Chen and Wang, this shows
that the worst-case additive error has order \(\sqrt{s}\) in Alon's
half-order and four-parameter problems and in Nash-Williams's two-order
problem.
\end{abstract}
\begin{keywords}
minimum out-degree, prescribed-order subdigraph, discrepancy
\end{keywords}

\section{Introduction}

A digraph here is finite, has no loops, and has at most one arc for each
ordered pair of vertices. Opposite arcs are allowed. For \(v\in V(D)\),
write \(N_D^+(v)\) for the set of out-neighbors of \(v\). The minimum
out-degree is \(\delta^+(D)=\min_{v\in V(D)}|N_D^+(v)|\), and \(D[X]\)
denotes the subdigraph induced by \(X\subseteq V(D)\).

In 1982 Nash-Williams~\cite{NW} asked whether every digraph on \(n+m\)
vertices of minimum out-degree at least \(q+r\) contains either an
\(n\)-vertex subdigraph of minimum out-degree at least \(q\) or an
\(m\)-vertex subdigraph of minimum out-degree at least \(r\), where
\(n,m\ge1\) and \(q,r\ge0\) are integers.
The undirected version is folklore and follows by choosing a partition
of sizes \(n\) and \(m\) that maximizes the total number of internal
edges~\cite{Alon06}.
Alon~\cite{Alon84} gave counterexamples with unequal orders and unequal
degree targets and later asked about the symmetric case \(n=m\) and
\(q=r\)~\cite{Alon06}.

For each positive integer \(s\), let \(d(s)\) be the largest integer \(d\)
such that, for every integer \(n\ge1\), every \(2n\)-vertex digraph of minimum
out-degree at least \(s\) contains an \(n\)-vertex subdigraph of minimum
out-degree at least \(d\). Alon proved \(d(s)\ge s/2-O(\sqrt{s\log s})\)
and asked whether \(s/2-d(s)\) is bounded. Steiner~\cite{Steiner}
constructed tournaments with deficit \(\Omega(\log s)\) for infinitely
many \(s\) and asked whether the worst-case deficit is \(\Theta(\sqrt{s})\)
for digraphs and for tournaments. Chen and Wang~\cite{CW} settled the
tournament case, giving a deficit of \(\Omega(\sqrt{s})\) for general
digraphs. We obtain the matching upper bound in a theorem covering
every prescribed order, as suggested by Alon~\cite{Alon06}.

\begin{theorem}\label{thm:main}
Let \(D\) be a digraph on \(N\ge1\) vertices with \(\delta^+(D)\ge s\),
where \(s\) is a positive integer. For every integer \(0\le m\le N\), there
is a set \(X\subseteq V(D)\) of size \(m\) such that
\[
       |N_D^+(v)\cap X|\ \ge\ \frac{m}{N}s-C\sqrt{s}
       \qquad\text{for every } v\in V(D).
\]
One may take \(C=2^{15}\).
\end{theorem}

For a uniformly random \(m\)-set \(Y\subseteq V(D)\),
\(\E|N_D^+(v)\cap Y|=(m/N)|N_D^+(v)|\). The theorem controls all
out-neighborhoods simultaneously. In particular,
\(\delta^+(D[X])\ge ms/N-C\sqrt{s}\) for \(m\ge1\).

For \(\alpha>1\), replacing the host order \(2n\) by \(\lfloor\alpha n\rfloor\)
in the definition of \(d(s)\) gives \(d(\alpha,s)\). Chen~\cite{Chen} asked
for \(d(\alpha,s)\) for integers \(\alpha\ge2\). For each fixed
\(\alpha>1\), Chen and Wang~\cite{CW} showed that the tournament deficit
is \(\Theta_\alpha(\sqrt{s})\), where subscripts indicate dependence of
the implicit constants. For general digraphs their construction gives
\(s/\alpha-d(\alpha,s)=\Omega_\alpha(\sqrt{s})\), while Alon's argument
gives the upper bound \(O_\alpha(\sqrt{s\log s})\). Theorem~\ref{thm:main}
improves the latter to \(O(\sqrt{s})\) uniformly in \(\alpha\).

\begin{corollary}\label{cor:ratio}
For all real \(\alpha>1\) and all positive integers \(s\),
\(d(\alpha,s)\ge s/\alpha-2^{15}\sqrt{s}\). For every fixed \(\alpha>1\),
\[
       \frac{s}{\alpha}-d(\alpha,s)=\Theta_\alpha(\sqrt{s})
       \qquad(s\to\infty).
\]
\end{corollary}

Since \(d(2,s)=d(s)\), the case \(\alpha=2\) answers Steiner's question
for general digraphs.

Our proof uses a covering theorem for set systems. For \(N\) points and at
most \(N\) sets, each of size at least \(s\), Matou\v{s}ek~\cite{Matousek}
proved that one can select at most \(N/2+O(N/\sqrt{s})\) points so that
more than half the points of each set are selected.
We obtain a uniform bound for every prescribed density \(p\).

\begin{theorem}\label{thm:cover}
Let \(s\) be a positive integer and let \(V\) have \(N\ge1\) elements.
Suppose that \(\F\) is a family of at most \(N\) subsets of \(V\) with
\(|A|\ge s\) for every \(A\in\F\).
For every \(p\in[0,1]\) there is a set \(P\subseteq V\) such that
\[
       |A\cap P|\ge p|A| \quad(A\in\F),
       \qquad |P|\le pN+\frac{2^{15}N}{\sqrt{s}} .
\]
\end{theorem}

\begin{proof}[Proof of Theorem~\ref{thm:main} from Theorem~\ref{thm:cover}]
Let \(C=2^{15}\) and \(p=m/N-C/\sqrt{s}\). If \(p\le0\), any \(m\)-set
suffices. Otherwise apply Theorem~\ref{thm:cover} to the out-neighborhoods
of \(D\), each of size at least \(s\). It gives a set \(P\) of size at most
\(pN+CN/\sqrt{s}=m\) meeting each out-neighborhood in at least a
\(p\)-fraction of its vertices. Any extension of \(P\) to an \(m\)-set
\(X\subseteq V(D)\) therefore satisfies
\(|N_D^+(v)\cap X|\ge p|N_D^+(v)|\ge ps=ms/N-C\sqrt{s}\)
for every \(v\in V(D)\).
\end{proof}

Starting with weight \(p\) at every point, we adapt Matou\v{s}ek's method
by combining a semi-random choice of a weighted transversal with
Lovett--Meka partial coloring. A Chernoff bound controls the cost of
the transversal, which offsets the rounding loss on sets with many
fractional coordinates. Each round fixes at least half the remaining
coordinates, and the first-round gain covers all subsequent net losses
in each set.

Section~\ref{sec:cover} proves Theorem~\ref{thm:cover} and
Corollary~\ref{cor:ratio}. Section~\ref{sec:remarks} derives sharp
worst-case error bounds for Alon's four-parameter problem and
Nash-Williams's alternative.

\section{Proof of Theorem~\ref*{thm:cover}}\label{sec:cover}

\subsection{Partial rounding and weighted transversals}

For a finite set \(U\), a vector \(x\in\mathbb R^U\), and \(A\subseteq U\), write
\(x(A)=\sum_{v\in A}x_v=\langle x,\mathbf 1_A\rangle\), where
\(\mathbf 1_A\) is the indicator of \(A\) and \(\mathbf 1=\mathbf 1_U\).
Let \(I_t\) denote the \(t\times t\) identity matrix. All logarithms are natural.

Letting the boundary tolerance tend to zero in the Lovett--Meka partial
coloring theorem gives the following existence form. We give a proof
using bounded steps in the subspaces of their edge-walk.

\Needspace{7\baselineskip}
\begin{lemma}[Lovett--Meka {\cite[Theorem~2.1]{LM}}, existence form]
\label{lem:lm}
Let \(u\ge1\) and \(d\ge0\) be integers, let \(b_1,\ldots,b_d\in\mathbb R^u\),
and let \(z_0\in[-1,1]^u\). If \(c_1,\ldots,c_d\ge0\) satisfy
\(\sum_{j=1}^d e^{-c_j^2/16}\le u/16\), then there exists
\(z\in[-1,1]^u\) with at least \(u/2\) coordinates in \(\{-1,1\}\) and
\[
  |\langle z-z_0,b_j\rangle|\le c_j\|b_j\|_2
                 \qquad(1\le j\le d).
\]
\end{lemma}

\begin{proof}
Discard zero rows and normalize the others to \(\|b_j\|_2=1\).
For a large integer \(T\), let \(\gamma=2/\sqrt T\) and
\(\eta=\gamma\sqrt u<1\), with \(\eta\le c_j/4\) whenever \(c_j>0\).
Let \(\xi_t=(\xi_{t,1},\ldots,\xi_{t,u})\), \(0\le t<T\), have independent
entries across all \(t,v\), with \(\Prob(\xi_{t,v}=1)=\Prob(\xi_{t,v}=-1)=1/2\).
At \(z_t\), the \emph{frozen} coordinates and rows are
\[
 \mathcal I_t=\{v:|(z_t)_v|\ge1-\eta\},\qquad
 \mathcal J_t=\{j:|\langle z_t-z_0,b_j\rangle|\ge c_j-\eta\}.
\]
Let \(Q_t\) project orthogonally onto the subspace defined by \(y_v=0\)
for \(v\in\mathcal I_t\) and \(\langle y,b_j\rangle=0\) for \(j\in\mathcal J_t\).
For \(t<T\), let \(z_{t+1}=z_t+\gamma Q_t\xi_t\). The increment satisfies
\((z_{t+1}-z_t)_v=0\) for \(v\in\mathcal I_t\) and
\(\langle z_{t+1}-z_t,b_j\rangle=\gamma\langle Q_t\xi_t,b_j\rangle=0\)
for \(j\in\mathcal J_t\), so both frozen sets are increasing. All \(z_t\) remain
in the cube and satisfy the row bounds, since each step has norm at most
\(\gamma\sqrt u=\eta\) and unfrozen constraints have slack greater than \(\eta\).

Let \((\mathcal G_t)\) be the filtration with \(\mathcal G_0\) trivial and
\(\mathcal G_t=\sigma(\xi_0,\ldots,\xi_{t-1})\), the \(\sigma\)-algebra
generated by the first \(t\) sign vectors. For a fixed row \(b_j\), write
\(S_t=\langle z_t-z_0,b_j\rangle\). Since \(Q_t\) is
\(\mathcal G_t\)-measurable and self-adjoint, the increment
\(S_{t+1}-S_t=\gamma\langle Q_t\xi_t,b_j\rangle
=\gamma\langle Q_tb_j,\xi_t\rangle\) has conditional mean zero,
so \((S_t)\) is a martingale.
By independence, \(\cosh x\le e^{x^2/2}\), and \(\|Q_tb_j\|_2\le1\),
\[
 \E[e^{\lambda(S_{t+1}-S_t)}\mid\mathcal G_t]
 =\prod_{v=1}^u\cosh\!\bigl(\lambda\gamma(Q_tb_j)_v\bigr)
 \le e^{\lambda^2\gamma^2/2}\qquad(\lambda\in\mathbb R).
\]
Since \(T\gamma^2=4\), the Azuma--Hoeffding bound for conditionally
sub-Gaussian increments~\cite[Theorem~2.19]{Wainwright} gives
\(\Prob(|S_T|\ge a)\le2e^{-a^2/8}\) for \(a>0\).
For \(c_j>0\), \(j\in\mathcal J_T\) implies \(|S_T|\ge3c_j/4\), so
\(\Prob(j\in\mathcal J_T)\le2e^{-c_j^2/16}\). This bound holds also
for \(c_j=0\), giving \(\E|\mathcal J_T|\le u/8\).

The cross term in \(\|z_t+\gamma Q_t\xi_t\|_2^2\) has conditional mean
zero. Since \(Q_t^{\mathsf T}Q_t=Q_t\) and
\(\E[\xi_t\xi_t^{\mathsf T}\mid\mathcal G_t]=I_u\), only
the diagonal terms of \(\|Q_t\xi_t\|_2^2=\xi_t^{\mathsf T}Q_t\xi_t\)
contribute to its conditional mean. Hence
\[
 \E[\|z_{t+1}\|_2^2-\|z_t\|_2^2\mid\mathcal G_t]
 =\gamma^2\sum_{v=1}^u(Q_t)_{vv}=\gamma^2\operatorname{rank}Q_t .
\]
Here \(\operatorname{tr}Q_t=\operatorname{rank}Q_t\) since \(Q_t\) is the
identity on its range and zero on its orthogonal complement.

Suppose that \(|\mathcal I_T|<u/2\) for every choice of the signs.
The frozen sets are increasing, so
\(\operatorname{rank}Q_t\ge u-|\mathcal I_t|-|\mathcal J_t|
\ge u-|\mathcal I_T|-|\mathcal J_T|\).
Since \(\E|\mathcal J_T|\le u/8\), this gives \(\E\operatorname{rank}Q_t>3u/8\).
Taking expectations in the increment identity and summing over \(t<T\), we obtain
\[
 \E\|z_T\|_2^2=\|z_0\|_2^2+\gamma^2\sum_{t=0}^{T-1}\E\operatorname{rank}Q_t
 >\tfrac38 T\gamma^2 u=\tfrac32 u ,
\]
contrary to \(\|z_T\|_2^2\le u\), since \(z_T\in[-1,1]^u\).
Thus for each sufficiently large \(T\) there is an endpoint with at least
\(\lceil u/2\rceil\) frozen coordinates. By compactness, along a subsequence \(z_T\to z\) with
the same \(\lceil u/2\rceil\) coordinates frozen. Since \(\eta\to0\),
these coordinates of \(z\) lie in \(\{-1,1\}\), and the row bounds pass to the limit.
\end{proof}

A zero threshold for the all-ones vector in Lemma~\ref{lem:lm}
ensures that partial rounding preserves the total weight.

\begin{lemma}\label{lem:round}
Let \(64\le u\le N\) be integers, let \(|U|=u\), and let \(\mathcal A\)
consist of at most \(N\) subsets of \(U\). For every \(x\in[0,1]^U\)
there is a vector \(y\in[0,1]^U\) with at least \(u/2\) coordinates in
\(\{0,1\}\) such that
\[
       y(U)=x(U),\qquad
       |y(A)-x(A)|\le K\sqrt{|A|\log(2N/u)}\quad(A\in\mathcal A),
       \qquad K=\sqrt{24}.
\]
\end{lemma}

\begin{proof}
Apply Lemma~\ref{lem:lm} with \(z_0=2x-\mathbf 1\), threshold \(0\)
for \(\mathbf 1\), and threshold \(c=\sqrt{96\log(2N/u)}\) for each
\(\mathbf 1_A\), \(A\in\mathcal A\). The threshold sum is at most
\[
 1+Ne^{-c^2/16}=1+N\left(\frac{u}{2N}\right)^6
 \le 1+\frac{u}{64}\le\frac{u}{16}
\]
since \(64\le u\le N\). For the resulting \(z\), the vector
\(y=(z+\mathbf 1)/2\) has at least \(u/2\) integral coordinates,
\(y(U)=x(U)\), and
\[
 |y(A)-x(A)|=\tfrac12|\langle z-z_0,\mathbf 1_A\rangle|
 \le \tfrac c2\sqrt{|A|}=K\sqrt{|A|\log(2N/u)}.\qedhere
\]
\end{proof}

With \(w_v=1-x_v\), the next lemma prescribes a gain for each set
before rounding, by random selection followed by repairs.

\begin{lemma}\label{lem:transversal}
Let \(U\) be a finite set, let \(0<\rho\le1\), and let
\(w_v\in[\rho,1]\) for every \(v\in U\).
For each \(A\) in a family \(\mathcal A\) of subsets of \(U\),
let \(0<\ell_A\le\rho|A|/2\). There is a set \(T\subseteq U\) such that
\[
 w(A\cap T)\ge\ell_A\quad(A\in\mathcal A),\qquad
 w(T)\le\rho|U|+\sum_{A\in\mathcal A}(\ell_A+1)e^{-\ell_A/4}.
\]
\end{lemma}

\begin{proof}
Choose \(T_0\subseteq U\) by including each \(v\in U\) independently
with probability \(\rho/w_v\). Then \(\E w(T_0)=\rho|U|\).
For \(A\in\mathcal A\), \(Z_A=w(A\cap T_0)\) is a sum of independent
\([0,1]\)-valued variables and has mean \(\mu_A=\rho|A|\ge2\ell_A\).
The multiplicative Chernoff bound gives
\[
 \Prob(Z_A<\ell_A)\le\Prob(Z_A\le\mu_A/2)
 \le e^{-\mu_A/8}\le e^{-\ell_A/4}.
\]
Starting from \(T=T_0\), consider the sets \(A\) with \(Z_A<\ell_A\)
in a fixed order. For each such \(A\), augment \(T\) by points of
\(A\setminus T\) until \(w(A\cap T)\ge\ell_A\).
Since \(w(A)\ge\rho|A|\) and \(w_v\le1\), each repair costs at most
\(\ell_A+1\). The resulting \(T\) meets every demand, and
\[
 \E w(T)\le \rho|U|+\sum_{A\in\mathcal A}(\ell_A+1)\Prob(Z_A<\ell_A)
 \le \rho|U|+\sum_{A\in\mathcal A}(\ell_A+1)e^{-\ell_A/4}.\qedhere
\]
\end{proof}

\subsection{Covering at an arbitrary density}

Each round raises the weights on a transversal and then rounds the
remaining coordinates if necessary.

\begin{proof}[Proof of Theorem~\ref{thm:cover}]
We may assume \(\F\ne\varnothing\) and \(0<p<1\), so \(s\le N\).
Let \(B=256\), \(K=\sqrt{24}\), and initially \(x=p\mathbf 1\in[0,1]^V\).
A point \(v\) is \emph{active} if \(0<x_v<1\). Integral coordinates remain fixed.

\smallskip\noindent\emph{One round.}
The iteration terminates when \(x\in\{0,1\}^V\). In each round, let
\(U\) be the set of active points, \(n=|U|>0\), and
\[
 r=sn/N,\qquad L=\log(2N/n),\qquad h=2B\sqrt{L/r}.
\]
For \(v\in U\), let \(w_v=1-x_v\), the cost of raising \(x_v\) to \(1\).
Let \(H=\{v\in U:w_v<h\}\) and \(U_0=U\setminus H\).
Let \(\mathcal A\) consist of the restrictions \(A\cap U_0\),
\(A\in\F\), of size at least \(r\).
If \(\mathcal A=\varnothing\), take \(T=\varnothing\). Otherwise
\(h\le w_v<1\) on \(U_0\), and Lemma~\ref{lem:transversal} with \(\rho=h\)
and \(\ell_S=h|S|/2\) gives \(T\subseteq U_0\) satisfying
\[
 w(S\cap T)\ge h|S|/2\quad(S\in\mathcal A),\qquad
 w(T)\le h|U_0|+\sum_{S\in\mathcal A}(\ell_S+1)e^{-\ell_S/4}.
\]
Raise the coordinates in \(H\cup T\) to \(1\), obtaining \(x'\). Then
\(x'(S)-x(S)=w(S\cap(H\cup T))\) for \(S\subseteq V\), and the remaining
active set is \(W=U_0\setminus T\). Write \(u=|W|\). If \(u<n/2\), the round
ends with \(x^+=x'\). If \(u\ge n/2\), then \(U_0\ne\varnothing\) and \(h<1\).
Thus \(n\ge r>4B^2L\ge 4B^2\log 2>128\), giving \(u\ge n/2>64\).
We then apply Lemma~\ref{lem:round} to \(x'|_W\) and \(\{A\cap W:A\in\F\}\),
extending the resulting vector by \(x'\) off \(W\) to obtain \(x^+\).
The rounding preserves \(x'(W)\) and leaves at most \(u/2\) active points.
In either case the new vector \(x^+\) has at most \(n/2\) active points
and satisfies \(x^+(V)=x'(V)\).

\smallskip\noindent\emph{Change in one round.}
Write \(\Delta(S)=x^+(S)-x(S)\) for \(S\subseteq V\).
Fix \(A\in\F\) and let \(t=|A\cap U_0|\).
When rounding is used, \(|A\cap W|\le t\) and \(\log(2N/u)\le L+\log 2\le2L\).
Thus Lemma~\ref{lem:round} bounds the rounding loss by \(K\sqrt{2tL}\).
If \(t\ge r\), then \(A\cap U_0\in\mathcal A\), and the gain before rounding
is at least \(w(A\cap T)\ge ht/2=Bt\sqrt{L/r}\ge B\sqrt{tL}\).
For \(t<r\) we still have \(x'(A)\ge x(A)\). Since \(B-\sqrt2 K\ge B/2\),
\begin{equation}\label{eq:gain}
 \Delta(A)\ge
 \begin{cases}
  (B/2)\sqrt{tL}, & t\ge r,\\
  -K\sqrt{2rL}, & t<r .
 \end{cases}
\end{equation}

To bound the total cost, suppose \(\mathcal A\ne\varnothing\). Then
\(h<1\), so \(r>4B^2L\). Write \(\ell=hr/2=B\sqrt{rL}\).
Since \(L\ge\log 2\),
\(\ell/8>B^2L/4\ge L\) and \(\ell/8=32\sqrt{rL}\ge\sqrt r\ge\log r\).
Thus \(\ell/4\ge L+\log r\). Since \((a+1)e^{-a/4}\) decreases for
\(a\ge3\), the bounds \(\ell_S\ge\ell>3\) and \(|\mathcal A|\le N\) give
\[
 \sum_{S\in\mathcal A}(\ell_S+1)e^{-\ell_S/4}
 \le(\ell+1)Ne^{-\ell/4}\le 2\ell Ne^{-L}/r=hn/2 .
\]
Hence \(w(T)\le h|U_0|+hn/2\), also valid for \(T=\varnothing\).
Together with \(w(H)\le h|H|\) and \(x^+(V)=x'(V)\), this gives
\begin{equation}\label{eq:cost}
 \Delta(V)=w(H)+w(T)\le hn+\tfrac12 hn=3Bn\sqrt{L/r}.
\end{equation}

\smallskip\noindent\emph{Summing over the rounds.}
Let \(n_i\) count the active points before round \(i\). Since \(n_1=N\)
and \(n_{i+1}\le n_i/2\), the number \(k\) of rounds is finite.
Let \(x^{(0)}=p\mathbf 1\) and let \(x^{(i)}\) be the vector after round
\(i\). Write \(\Delta_i(S)=x^{(i)}(S)-x^{(i-1)}(S)\).
With \(\theta_i=n_i/N\le 2^{1-i}\), the parameters in round \(i\) are
\(r_i=s\theta_i\), \(L_i=\log(2/\theta_i)\), and \(h_i=2B\sqrt{L_i/r_i}\).
For \(0<t\le1\),
\(t^{1/3}\log(2/t)\le\log 2+3/e<2\), since
\(\max_{0<t\le1}t^{1/3}\log(1/t)=3/e\). Thus
\begin{equation}\label{eq:series}
 \sum_{i=1}^k\sqrt{\theta_iL_i}
 \le\sqrt2\sum_{i=1}^k\theta_i^{1/3}
 \le\frac{\sqrt2}{1-2^{-1/3}}<8 .
\end{equation}

Let \(P=\{v\in V:x_v^{(k)}=1\}\), so \(x^{(k)}=\mathbf 1_P\).
In the first round \(w_v=1-p\) for all \(v\). If \(1-p<h_1\), then
\(H=P=V\) meets every covering requirement. In the remaining case
\(U_0=V\), so for every \(A\in\F\) we have \(t=|A|\ge r_1=s\).
Since \(L_1=\log 2\),
\eqref{eq:gain} gives \(\Delta_1(A)\ge(B/2)\sqrt{s\log 2}\). By
\eqref{eq:gain} and \eqref{eq:series},
\[
 \sum_{i=2}^k\max\{0,-\Delta_i(A)\}
 \le K\sqrt{2s}\sum_{i=2}^k\sqrt{\theta_iL_i}
 <8K\sqrt{2s}<(B/2)\sqrt{s\log 2}.
\]
Hence \(|A\cap P|=p|A|+\sum_{i=1}^k\Delta_i(A)\ge p|A|\).
Finally, \(n_i\sqrt{L_i/r_i}=(N/\sqrt s)\sqrt{\theta_iL_i}\), so in
both cases \eqref{eq:cost} and \eqref{eq:series} give
\[
 |P|-pN=\sum_{i=1}^k\Delta_i(V)
 \le \frac{3BN}{\sqrt s}\sum_{i=1}^k\sqrt{\theta_iL_i}
 <\frac{24BN}{\sqrt s}\le\frac{2^{15}N}{\sqrt s}.\qedhere
\]
\end{proof}

\begin{proof}[Proof of Corollary~\ref{cor:ratio}]
For any \(n\ge1\) and any digraph \(D\) of order \(N=\lfloor\alpha n\rfloor\)
with \(\delta^+(D)\ge s\), Theorem~\ref{thm:main} gives an \(n\)-set \(X\) with
\(\delta^+(D[X])\ge ns/N-2^{15}\sqrt{s}\ge s/\alpha-2^{15}\sqrt{s}\).
For each fixed \(\alpha>1\), Chen and Wang's tournament construction
\cite[Proposition~3.1]{CW} gives \(d(\alpha,s)\le s/\alpha-c_\alpha\sqrt{s}\)
for some \(c_\alpha>0\) and all sufficiently large \(s\).
\end{proof}

\begin{remark}
For any family \(\F\) as in Theorem~\ref{thm:cover} and any integer
\(0\le m\le N\), the proof of Theorem~\ref{thm:main} gives an
\(m\)-element set \(X\subseteq V\) with
\(|A\cap X|\ge ms/N-2^{15}\sqrt{s}\) for every \(A\in\F\).
\end{remark}

\section{Concluding remarks}\label{sec:remarks}

\subsection{Alon's four-parameter question}
At the end of Section~4 of \cite{Alon06}, Alon asks for all quadruples
\((N,m,s,d)\) for which every \(N\)-vertex digraph of minimum out-degree at
least \(s\) has an \(m\)-vertex subdigraph of minimum out-degree at least
\(d\). For integers \(1\le m\le N\) and \(1\le s<N\), the largest such
\(d\) is
\[
 F(N,m,s)=\min_{\substack{|V(D)|=N\\ \delta^+(D)\ge s}}\,
           \max_{\substack{X\subseteq V(D)\\ |X|=m}}\delta^+(D[X]).
\]
The half-order parameter in Alon's Problem~4.1 is
\(d(s)=\min_{n:\,2n\ge s+1}F(2n,n,s)\).

\Needspace{8\baselineskip}
\begin{corollary}\label{cor:four}
For \(1\le m\le N\) and \(1\le s<N\), let \(a=ms/N\) and \(C=2^{15}\).
Then
\[
  \max\{0,\,s+m-N,\,\lceil a-C\sqrt{s}\rceil\}
      \ \le\ F(N,m,s)\ \le\ \lfloor a\rfloor .
\]
The supremum of \(ms/N-F(N,m,s)\) over \(N>s\) and \(1\le m\le N\)
is \(\Theta(\sqrt{s})\) as \(s\to\infty\). Restricted to
\(N=\lfloor\alpha m\rfloor\) for any fixed \(\alpha>1\), it is
\(\Theta_\alpha(\sqrt{s})\).
\end{corollary}

\begin{proof}
Theorem~\ref{thm:main} gives \(F(N,m,s)\ge\lceil a-C\sqrt{s}\rceil\).
Deleting \(N-m\) vertices gives the other lower bound,
\(F(N,m,s)\ge\max\{0,s+m-N\}\).
For the upper bound, let \(D\) have vertex set \(\mathbb Z/N\mathbb Z\)
and \(N_D^+(x)=\{x+1,\ldots,x+s\}\). Write any \(m\)-set as
\(X=\{x_1<\cdots<x_m\}\) in \(\{0,\ldots,N-1\}\) and let
\(x_{i+m}=x_i+N\). For \(j=\delta^+(D[X])\), each interval
\((x_i,x_i+s]\) contains at least \(j\) points of the extended sequence.
Thus \(x_{i+j}-x_i\le s\), and
\[
  ms\ge\sum_{i=1}^m(x_{i+j}-x_i)
     =\sum_{t=0}^{j-1}\sum_{i=1}^m(x_{i+t+1}-x_{i+t})=jN .
\]
Hence \(F(N,m,s)\le\lfloor a\rfloor\), while the lower bound gives
\(a-F(N,m,s)\le C\sqrt{s}\) uniformly.
For fixed \(\alpha>1\), choose \(m\) attaining
\(d(\alpha,s)=\min_{m:\,\lfloor\alpha m\rfloor>s}F(\lfloor\alpha m\rfloor,m,s)\).
With \(N=\lfloor\alpha m\rfloor\), Corollary~\ref{cor:ratio} gives
\(a-F(N,m,s)\ge s/\alpha-d(\alpha,s)=\Omega_\alpha(\sqrt{s})\).
\end{proof}

At \(s=N-1\) the bounds coincide, giving
\(F(N,m,N-1)=m-1\).

\Needspace{8\baselineskip}
\subsection{Nash-Williams's alternative}
For the lower bound on the common additive error in Nash-Williams's
alternative, we construct a regular tournament with a square-root
deficit at both prescribed orders.

\begin{lemma}\label{lem:two-orders}
Fix \(0<p<1\). For every sufficiently large integer \(s\) there is a
regular tournament \(T\) on \(M=2s+O_p(1)\) vertices, of out-degree at
least \(s\), and an integer \(k=pM+O(1)\) such that
\[
  \delta^+(T[X])\le (h-1)/2-c_p\sqrt M
  \quad\text{whenever } |X|=h,\qquad h\in\{k,M-k\},
\]
where \(c_p>0\) depends only on \(p\).
\end{lemma}

\begin{proof}
By interchanging the two orders we may assume \(p\le1/2\).
Let \(k=\lceil p(2s+2)\rceil\) and let \(M\) be an odd integer nearest
to \(k/p\). Since \(2s+2\le k/p<2s+2+1/p\) and \(|M-k/p|\le1\),
we have \(M\ge2s+1\), \(M=2s+O_p(1)\), \(|k-pM|\le p\), and
\[
  \left|M-\frac{M-k}{1-p}\right|
          =\frac p{1-p}|M-k/p|\le1 .
\]
Let \(T\) be a uniformly random labelled regular tournament on \(M\)
vertices, so \(\delta^+(T)=(M-1)/2\ge s\). Write \(H=\{k,M-k\}\).
For fixed \(\gamma>0\) and \(X\subseteq V(T)\) of size \(h\in H\), let
\[
  E_X=\{\delta^+(T[X])\ge(h-1)/2-\gamma\sqrt h\}.
\]
Applying \cite[Lemma~3.4]{CW} with \((h,\alpha)=(k,1/p)\) and
\((M-k,1/(1-p))\) gives \(\Prob(E_X)\le h(B_p\gamma)^h\) for all
sufficiently large \(M\), where \(B_p>0\) depends only on \(p\).
Take \(\gamma=2^{-4/p}/B_p\). Since \(\min H\ge pM-p\ge pM/2\),
the union bound gives
\[
 \Prob\!\left(\bigcup_{|X|\in H}E_X\right)
 \le\sum_{h\in H}\binom Mh h(B_p\gamma)^h
 \le 2^{M+1}M(B_p\gamma)^{pM/2}=2M\,2^{-M}<1 .
\]
The assertion follows with \(c_p=\gamma\sqrt{p/2}\).
\end{proof}

\begin{corollary}\label{cor:nw}
Let \(n,m\ge1\) and \(q,r\ge0\) be integers with \(S=q+r\ge1\).
Let \(C=2^{15}\). Every digraph on \(n+m\) vertices of minimum out-degree
at least \(S\) contains an \(n\)-vertex induced subdigraph of minimum
out-degree at least \(q-e\), or an \(m\)-vertex induced subdigraph of
minimum out-degree at least \(r-e\), where
\[
  e=\max\!\left\{0,\ C\sqrt S-
          \left|q-\frac{nS}{n+m}\right|\right\}.
\]
Let \(E(S)\) be the least \(\varepsilon\ge0\) for which this alternative
holds with \(e=\varepsilon\) for all \(n,m,q,r\) with \(q+r=S\).
Then \(E(S)=\Theta(\sqrt S)\) as \(S\to\infty\). For each fixed \(0<p<1\) and all
sufficiently large \(S\), there are examples requiring an allowance
of at least \(c'_p\sqrt S\), where \(c'_p>0\) depends only on \(p\), with \(q=\lfloor pS\rfloor\) and
\(n=p(n+m)+O(1)\).
\end{corollary}

\begin{proof}
Let \(a=nS/(n+m)-q\), so \(mS/(n+m)-r=-a\).
Choose \((h,t)=(n,q)\) if \(a\ge0\) and \((h,t)=(m,r)\) otherwise.
Then \(hS/(n+m)=t+|a|\), and Theorem~\ref{thm:main} gives an
\(h\)-set \(X\) in any such digraph \(D\) with
\(\delta^+(D[X])\ge t+|a|-C\sqrt S\ge t-e\). Thus \(E(S)\le C\sqrt S\).
For the lower bound, take the tournament of Lemma~\ref{lem:two-orders}
with \(s=S\) and let \(n=k\), \(m=M-k\), \(q=\lfloor pS\rfloor\),
and \(r=S-q\). The estimates \(M=2S+O_p(1)\) and \(k=pM+O(1)\) imply
\(n=2q+O_p(1)\) and \(m=2r+O_p(1)\). Hence, for either
\((h,t)\in\{(n,q),(m,r)\}\) and every \(h\)-set \(X\),
\[
 \delta^+(T[X])\le (h-1)/2-c_p\sqrt M
 \le t+O_p(1)-c_p\sqrt M\le t-(c_p/2)\sqrt S
\]
for large \(S\). Thus \(c'_p=c_p/2\) suffices, and \(p=1/2\) gives
\(E(S)\ge c'_{1/2}\sqrt S\).
\end{proof}

In particular, \(e=0\) whenever \(|mq-nr|\ge(n+m)C\sqrt S\).
Separate allowances \(2C\sqrt q\) and \(2C\sqrt r\) also suffice,
since the two lower bounds from Theorem~\ref{thm:main} sum to
\(S-2C\sqrt S\ge(q-2C\sqrt q)+(r-2C\sqrt r)\).

\section*{Use of AI}
Discussions with ChatGPT helped us identify Matou\v{s}ek's use of a
transversal before partial coloring as the starting point for our
argument. With this assistance we developed the weighted selection
argument for arbitrary densities and derived the prescribed-order
theorem from the resulting covering bound. We also used ChatGPT to
revise the exposition. The authors take responsibility for the proofs
and the final text.

\Needspace{9\baselineskip}

\end{document}